\documentclass[11pt]{amsart}
\usepackage[margin=1.4in]{geometry}
\usepackage{amssymb}
\usepackage{microtype}
\usepackage[hidelinks]{hyperref}
\hypersetup{pdftitle={Stable minimal hypersurfaces in positively curved 5-manifolds},
  pdfauthor={Han Hong and Gaoming Wang},
  pdfkeywords={stable minimal hypersurfaces, scalar curvature, volume comparison}}

\numberwithin{equation}{section}
\newtheorem{theorem}{Theorem}[section]
\newtheorem{lemma}[theorem]{Lemma}
\newtheorem{proposition}[theorem]{Proposition}
\newtheorem{corollary}[theorem]{Corollary}
\theoremstyle{remark}
\newtheorem{remark}[theorem]{Remark}
\newtheorem{example}[theorem]{Example}
\DeclareMathOperator{\osc}{osc}
\DeclareMathOperator{\Vol}{Vol}
\newcommand{\arxiv}[1]{\href{https://arxiv.org/abs/#1}{arXiv:#1}}
\newcommand{\Ric}{\operatorname{Ric}}
\newcommand{\Sec}{\operatorname{Sec}}
\newcommand{\dd}{\,\mathrm{d}}
\newcommand{\dV}{\,\mathrm{d}V_g}
\newcommand{\D}{\mathcal D}
\newcommand{\R}{\mathbb R}
\newcommand{\eps}{\varepsilon}

\allowdisplaybreaks[1]
\begin{document}
\title[Stable minimal hypersurfaces in dimension five]
  {Stable minimal hypersurfaces in positively curved 5-manifolds}
\author{Han Hong}
\address{Department of Mathematics and Statistics, Beijing Jiaotong
University, Beijing 100044, China}
\email{hanhong@bjtu.edu.cn}
\author{Gaoming Wang}
\address{Beijing Institute of Mathematical Sciences and Applications,
Beijing 101408, China}
\email{wanggaoming@bimsa.cn}
\makeatletter
\@ifundefined{subjclassname@2020}{\@namedef{subjclassname@2020}{\textup{2020} Mathematics Subject Classification}}{}
\makeatother

\begin{abstract}
We prove that a complete two-sided stable minimal hypersurface in a
complete five-manifold with nonnegative sectional curvature and uniformly
positive scalar curvature is totally geodesic and has vanishing normal
Ricci curvature. Along the proof, we also discover that on a complete $n$-manifold with
nonnegative Ricci curvature, every ball of radius $R$ has volume at most
$C(n,k)\kappa^{-k/2}R^{n-k}$ if the $k$-th largest Ricci eigenvalue
is bounded below by $\kappa>0$ throughout the manifold.
\end{abstract}
\maketitle

\section{Introduction}

Let $M^{n-1}\to (X^n,\bar g)$ be a two-sided minimal immersion with
induced metric $g$, unit normal $\nu$, and second fundamental form $A$.
The immersion is stable if
\begin{equation}\label{stab}
  \int_M q\phi^2\dV\le\int_M|\nabla\phi|^2\dV
  \quad\text{for all }\phi\in C_c^\infty(M),
  \qquad q=|A|^2+\overline{\Ric}(\nu,\nu).
\end{equation}
Here and below a bar denotes an ambient curvature quantity.

For surfaces, the stability inequality places strong restrictions on
the conformal type of $M$. Let $M$ be a complete, connected, oriented
stable minimal surface without boundary in a complete oriented
three-manifold of nonnegative scalar curvature. In the compact case,
Schoen and Yau \cite{SY} showed that $M$ is a sphere or a torus.
In the noncompact case, Fischer-Colbrie and Schoen
\cite[Theorem~3]{FCS} proved that $M$ is conformally equivalent to
the plane or the cylinder. In both the torus and cylinder cases the
surface is flat and totally geodesic, and the ambient scalar curvature
vanishes along it (see \cite{SY,FCS} and \cite[Proposition~C.1]{CCE}).

In Euclidean space, the stable Bernstein problem asks in which
dimensions every complete, connected, two-sided stable minimal
immersion $M^{n-1}\to\R^n$ without boundary has image an affine
hyperplane. For $n=3$, this was proved independently by do Carmo and
Peng \cite{dCP}, Fischer-Colbrie and Schoen \cite{FCS}, and Pogorelov
\cite{Pog}. Chodosh and Li \cite{CL} settled the case $n=4$ without
any volume growth assumption. For other proofs, see
\cite{CLanis,CMR,CCMMR,MR,Lynch}. Chodosh, Li, Minter, and Stryker
\cite{CLMS} proved the result for $n=5$, and Mazet \cite{Maz} for $n=6$.
Hong, Li, and Wang \cite{HLW} used a Green function argument to
obtain the theorem for the remaining dimension $n=7$. This dimension is sharp. In $\R^8$,
the Hardt--Simon foliation associated with the area-minimizing
Simons cone gives smooth, complete, nonflat examples
\cite{BDGG,HS}.

In a curved ambient manifold, one asks when stability forces both
$A$ and $\overline{\Ric}(\nu,\nu)$ to vanish.
If $X$ has nonnegative Ricci curvature and $M$ is closed, taking
$\phi=1$ gives $q\equiv0$. For a complete noncompact $M$, the same
argument works if one can approximate $1$ locally by compactly
supported functions whose Dirichlet energies tend to zero.
The problem is to obtain such functions from the geometry of $X$
and the stability of the immersion.

In ambient dimension four, Chodosh, Li, and Stryker
\cite[Theorem~1.3]{CLS} proved rigidity under nonnegative sectional
curvature, uniformly positive scalar curvature, and weakly bounded
geometry. In \cite[Theorem~1.1]{HW} we removed the last technical assumption.
Chodosh, Li, and Stryker \cite[Remark~1.8]{CLS} identified five as
the expected critical ambient dimension to obtain such rigidity result. Chodosh subsequently asked
whether rigidity holds in this dimension under a bounded geometry
assumption \cite[p.~19, question~(1)]{Cho}. The following theorem answers this question without assuming bounded geometry.

\begin{theorem}\label{thm}
Let $(X^5,\bar g)$ be a complete Riemannian manifold with
\begin{equation*}
   \overline{\Sec}\ge0,\qquad \overline R\ge\kappa>0 .
\end{equation*}
Then every complete, connected, two-sided stable minimal immersion
$(M^4,g)\to (X^5,\bar g)$ without boundary satisfies
\begin{equation*}
                A\equiv0,\qquad \overline{\Ric}(\nu,\nu)\equiv0 .
\end{equation*}
\end{theorem}

In particular, if $\overline{\Ric}>0$ everywhere and $X$ is compact, no such immersion
exists. The slice
$S^2(1)\times\R^2\subset S^2(1)\times\R^3$ gives a noncompact example.
Its intrinsic balls have quadratic volume growth. This is the largest
possible order of growth.

\begin{corollary}\label{growth}
Under the hypotheses of Theorem~\ref{thm}, there is a universal constant
$C$ such that for every $o\in M$ and $R>0$,
\begin{equation*}
                 \Vol_g(B_R^g(o))\le C\kappa^{-1} R^2 .
\end{equation*}
In particular, if $M$ is noncompact, then it is parabolic.
\end{corollary}

The volume estimate in Corollary~\ref{growth} is a special case of
an intrinsic comparison theorem. In Theorem~\ref{thm:ricci-volume}
we show that if a complete $n$-manifold has nonnegative Ricci curvature
and at least $k$ Ricci eigenvalues bounded below by $\kappa>0$ at every
point, then
\begin{equation*}
 \Vol_g(B_R^g(o))\le C(n,k)\kappa^{-k/2}R^{n-k}.
\end{equation*}
Indeed, once Theorem~\ref{thm} gives $q\equiv0$, Lemma~\ref{rank}
shows that $\Ric_g\ge0$ and that two of its eigenvalues are bounded
below by a universal positive multiple of $\kappa$. Taking $n=4$ and
$k=2$ recovers the quadratic bound.

Before this result, in 2024 Hong and Yan \cite[Theorem~1.8]{HY} proved rigidity in dimension five
assuming weakly bounded geometry, nonnegative $3$-intermediate Ricci
curvature, and a uniform positive lower bound for $k$-triRic for
some $k\in[1,2]$. The manifold $S^2(1)\times\R^3$ has scalar curvature $2$, while $k$-triRic vanishes on an orthonormal triple tangent to
the Euclidean factor. This new curvature was defined to adapt the method of $\mu$-bubble used in \cite{CLS}. On the other hand, idea in \cite{HW} can not be extended into dimension five because we have used Gauss-Bonnet formula there.

\begin{example}[Sharpness of the dimension]
In dimension six, Chodosh, Li, and Stryker \cite[Appendix~B.3]{CLS}
gave a totally geodesic stable example with positive normal Ricci
curvature. The same product construction also gives an example with
nonzero second fundamental form. Indeed, take the complete two-sided
stable minimal hypersurface $\Sigma^3\subset Y^4$ from
\cite[Theorem~1.2]{HW}. The complete manifold $Y$ has positive
sectional curvature and $A_\Sigma\not\equiv0$. Then
\begin{equation*}
          \Sigma^3\times S^2(1)\ \subset\ Y^4\times S^2(1)
\end{equation*}
is complete, two-sided and minimal. The ambient sectional curvature is
nonnegative and its scalar curvature is at least $2$. The Jacobi
potential $q_\Sigma$ is pulled back from $\Sigma$. For every compactly
supported test $\phi$ on the product, the quadratic form splits as
\begin{equation*}
 Q_{\Sigma\times S^2}(\phi)=\int_{S^2}Q_\Sigma(\phi(\cdot,\omega))\dd\omega
     +\int_{\Sigma\times S^2}|\nabla_{S^2}\phi|^2\ge0.
\end{equation*}
Here $Q$ denotes the difference between the right and left sides of
\eqref{stab}. Since the second fundamental form restricts to $A_\Sigma$
on each slice, total geodesicity fails. Taking further products with
Euclidean spaces gives examples in all higher dimensions.
\end{example}

\subsection{Outline of the proof}
The Gauss equation gives $\Ric_g\ge-\tfrac34 qg$. Even under
nonnegative ambient sectional curvature we have no a priori uniform
lower bound for $\Ric_g$. We show in Section~\ref{sec:intrinsic} that
adding a suitable multiple of $qg$ gives a nonnegative tensor $P$
with two eigenvalues bounded below by a positive multiple of $\kappa$.

To use this information, we construct a positive supersolution
$-\Delta u\ge\delta qu$ for which $h=u^{2\gamma}g$ is complete.
For $M^3\to\R^4$, Catino, Mastrolia, and Roncoroni
\cite[Lemma~2.3]{CMR} prove completeness by the second variation along
a minimizing geodesic, while our construction on $M^4$ also gives
the quantitative lower bound \eqref{floor} for $u^\gamma$.
An arbitrary positive solution may give an incomplete metric (see Remark~\ref{incomplete}). In
Sections~\ref{sec:green} and~\ref{sec:conf} we use a Green potential
$G$ to impose two lower bounds on $u$. One controls the rate at which
$G$ can decrease along curves of finite $h$-length. The other then
bounds $u$ away from zero on each bounded $h$-ball.

Write $f=\gamma\log u$. The measure $d\mu=e^{2f}\dV$ is determined
by the identity
\begin{equation}\label{energy}
      \int_M|\nabla_g\phi|^2\dV=\int_M|\nabla_h\phi|^2\dd\mu .
\end{equation}
Our goal is to prove quadratic growth of $\mu$ on $h$-balls. We
parametrize minimizing $h$-geodesics by $g$-arclength, as in the mixed
radial comparison of \cite{MR}. The resulting Jacobian estimate
in Section~\ref{sec:radial} retains a negative term involving the
derivative of $f$ along the geodesic.

In Section~\ref{sec:pairs} we average over minimizing segments as in
Kong and Zhu \cite[Section~5]{KZ}. We use the invariant measure of the
$h$-geodesic flow parametrized by $g$-arclength. For a similar change
of parameter on surfaces, see Chodosh and Vikman \cite[Lemma~6]{CV}.
On a long minimizing segment,
the two positive eigenvalues of $P$ restrict the possible tangent
directions at many interior points. Averaging over these points
gives the desired gain of two powers of the radius. The change of
variables also introduces a conformal factor at each endpoint.
The negative term in the Jacobian estimate controls these factors
even as an endpoint approaches the cut locus. The two resulting
one-variable bounds are integrable because their exponent is strictly
less than one. In Section~\ref{sec:proof} we apply \eqref{stab} to
logarithmic cutoffs.

\subsection*{Acknowledgments}
The first author is supported by the Fundamental Research Funds for the
Central Universities (grant no.~YA26JBMC00040) and the National Natural
Science Foundation of China (grant no.~12401058).

\subsection*{AI disclosure}
The proof builds substantially on our previous work and represents a natural continuation of the methods developed there.
In extensive discussions with us,
\mbox{ChatGPT} (versions 5.6, 6.1, 6.2, and 6.3) suggested
how to combine these methods with recent advances on related problems.
This insight was crucial to the proof. We also used OpenAI's Codex
to help check calculations and references and to draft and revise the
manuscript. We have personally checked the mathematical arguments and
references and take full responsibility for the paper.

\section{Curvature inequalities on the hypersurface}\label{sec:intrinsic}

Throughout the proof $C$ denotes a positive numerical constant that
may change from line to line. We indicate dependence on the base
point and the chosen conformal factor by $C_o$.

For any orthonormal frame $e_1,\ldots,e_4$, the Gauss equation
and minimality give
\begin{equation}\label{gauss}
 \Ric(e_1,e_1)=\sum_{i=2}^4\overline K(e_1,e_i)-|Ae_1|^2\ge-\tfrac34 q .
\end{equation}

Let $3/2<p<2$ and $0<\gamma,\delta<1$ satisfy
\begin{equation}\label{params}
  \gamma\delta>\tfrac34,\qquad
  \delta<\frac{2\gamma p-1}{\gamma^2p^2}.
\end{equation}
We use the first inequality in the following lemma and the second
in the construction of the conformal metric. We choose the parameters
in Section~\ref{sec:conf} after proving Lemma~\ref{green}.

\begin{lemma}\label{rank}
The tensor $P=\Ric_g+\gamma\delta qg$ is nonnegative and has at least
two eigenvalues bounded below by $\lambda\kappa$ at each point, where
$\lambda=\min\{(\gamma\delta-3/4)/4,1/24\}>0$.
\end{lemma}
\begin{proof}
By \eqref{gauss} and the first inequality in \eqref{params},
$P\ge(\gamma\delta-3/4)qg\ge0$. If $q\ge\kappa/4$, this gives
$P\ge\lambda\kappa g$.
Otherwise, choose an orthonormal eigenframe of $P$. In this frame,
\begin{equation*}
 \sum_{1\le i<j\le4}\overline K(e_i,e_j)
   =\tfrac12\overline R-\overline{\Ric}(\nu,\nu)>\kappa/4.
\end{equation*}
Thus $\overline K(e_i,e_j)\ge\kappa/24$ for some $i<j$.
By the Gauss equation in \eqref{gauss} and $|Ae_i|^2\le\frac34|A|^2\le\frac34 q$,
we may discard all but one of the nonnegative ambient sectional curvatures to obtain
\begin{align*}
 P(e_i,e_i)
 &=\sum_{k\ne i}\overline K(e_i,e_k)-|Ae_i|^2+\gamma\delta q\\
 &\ge\overline K(e_i,e_j)+\left(\gamma\delta-\frac34\right)q
 \ge\frac{\kappa}{24}.
\end{align*}
Interchanging $i$ and $j$ gives the same bound for $P(e_j,e_j)$.
\end{proof}

The rest of the argument is intrinsic. We shall use only completeness,
stability inequality \eqref{stab}, the lower bound
$\Ric_g\ge-\tfrac34 qg$, and the conclusion of Lemma~\ref{rank}.

\section{A weighted estimate for a Green potential}\label{sec:green}

If $q\equiv0$, we are done. In this section and the next we assume $q\not\equiv0$.
Let $\D$ be the completion of $C_c^\infty(M)$ with respect to the
Dirichlet norm $\|\phi\|_{\D}=\|\nabla\phi\|_{L^2(M)}$.
We first show that $\D$ embeds continuously into $H^1_{\mathrm{loc}}(M)$.

Fix a relatively compact ball $B$ on which $q\ge c_B>0$.
For every $\phi\in C_c^\infty(M)$, stability gives
\begin{equation*}
 c_B\int_B\phi^2\dV\le\int_M q\phi^2\dV
 \le\int_M|\nabla\phi|^2\dV .
\end{equation*}
Let $\Omega$ be a smooth, connected, relatively compact domain
containing $\overline B$, and write
$\phi_\Omega=|\Omega|^{-1}\int_\Omega\phi\dV$.
By the Poincar\'e inequality,
\begin{equation*}
 \int_\Omega|\phi-\phi_\Omega|^2\dV
 \le C_\Omega\int_\Omega|\nabla\phi|^2\dV .
\end{equation*}
The estimate on $B$ now controls the average. Indeed,
\begin{align*}
 |B|\phi_\Omega^2
 &\le 2\int_B|\phi-\phi_\Omega|^2\dV+2\int_B\phi^2\dV\\
 &\le 2C_\Omega\int_\Omega|\nabla\phi|^2\dV
       +\frac{2}{c_B}\int_M|\nabla\phi|^2\dV .
\end{align*}
It follows that
\begin{equation*}
 \int_\Omega\phi^2\dV
 =\int_\Omega|\phi-\phi_\Omega|^2\dV+|\Omega|\phi_\Omega^2
 \le C_{\Omega,B}\int_M|\nabla\phi|^2\dV .
\end{equation*}
Thus $\|\phi\|_{H^1(\Omega)}\le C_{\Omega,B}\|\nabla\phi\|_{L^2(M)}$.
Every compact subset of $M$ lies in such a domain. Hence each Cauchy
sequence in the Dirichlet norm converges in $H^1_{\mathrm{loc}}(M)$,
and the $L^2(M)$ limit of its gradients is the weak gradient of the
local limit. This proves the claimed embedding.

Choose a nonzero $\rho\in C_c^\infty(M)$ with $0\le\rho\le q$ and
$\operatorname{supp}\rho\subset\{q>0\}$. By stability,
\begin{equation*}
 \left|\int_M \rho\phi\dV\right|
 \le \|\rho\|_{L^1(M)}^{1/2}\|\nabla\phi\|_{L^2(M)} .
\end{equation*}
Thus $\phi\mapsto\int_M\rho\phi\dV$ is a bounded linear functional
on $\D$. The bilinear form
$(u,\phi)\mapsto\int_M\langle\nabla u,\nabla\phi\rangle\dV$
is continuous and coercive on $\D$, since it is the Dirichlet inner
product. By the Lax--Milgram theorem, there is a unique $G\in\D$ with
\begin{equation*}
 \int_M\langle\nabla G,\nabla\phi\rangle\dV
 =\int_M\rho\phi\dV
 \qquad\text{for all }\phi\in\D .
\end{equation*}
In particular, $-\Delta G=\rho$ in the weak sense, so elliptic
regularity gives $G\in C^\infty(M)$. Taking
$\phi=G^-=\max\{-G,0\}\in\D$ in the weak formulation of $-\Delta G=\rho$ gives
$-\int_M|\nabla G^-|^2\dV=\int_M\rho G^-\dV\ge0$.
Hence $G^-=0$, and the strong maximum principle gives $G>0$
since $\rho\not\equiv0$.

Approximating $G$ in the Dirichlet norm by compactly supported smooth
functions and applying \eqref{stab} and Fatou's lemma, we obtain
\begin{equation*}
 \int_M qG^2\dV\le\int_M|\nabla G|^2\dV<\infty .
\end{equation*}

Set $w=|\nabla\log G|$. The next estimate controls the logarithmic
gradient term in the lower barrier of Section~\ref{sec:conf}.

\begin{lemma}\label{green}
For $p<2$ sufficiently close to $2$ and $a>0$ sufficiently small,
\begin{equation*}
 \int_M G^{-2a}\bigl(w^{2p-2}|\nabla w|^2+w^{2p+2}+q w^{2p}\bigr)<\infty .
\end{equation*}
\end{lemma}
\begin{proof}
For $0<\eps\le1$, set $v=\log(G+\eps)$. Away from
$\operatorname{supp}\rho$ we have $\Delta v=-|\nabla v|^2$.
At points where $\nabla v\ne0$, let $n=\nabla v/|\nabla v|$ and write
$X=\nabla^2v(n,n)$ and $Y=\nabla^2v(n,\cdot)|_{n^\perp}$. Then
$|\nabla|\nabla v||^2=X^2+|Y|^2$. Since the restriction of $\nabla^2v$
to $n^\perp$ has trace $\Delta v-X=-|\nabla v|^2-X$, we have
\begin{align*}
 |\nabla^2v|^2
 &\ge X^2+2|Y|^2+\tfrac13\bigl(|\nabla v|^2+X\bigr)^2\\
 &=\tfrac43 X^2+2|Y|^2+\tfrac23 X|\nabla v|^2+\tfrac13|\nabla v|^4 .
\end{align*}
Using $\langle\nabla v,\nabla\Delta v\rangle=-2X|\nabla v|^2$
and \eqref{gauss} in Bochner's formula gives
\begin{equation}\label{boch}
 \tfrac12\Delta|\nabla v|^2\ge
 \tfrac43 X^2+2|Y|^2-\tfrac43 X|\nabla v|^2
 +\tfrac13|\nabla v|^4-\tfrac34q|\nabla v|^2 .
\end{equation}

Let $\eta\in C_c^\infty(M\setminus\operatorname{supp}\rho)$.
We multiply \eqref{boch} by $\eta^2 e^{-2av}|\nabla v|^{2p-2}$ and
integrate over $M$. Since $p>3/2$, both $|\nabla v|^{2p-2}$ and
$|\nabla v|^p$ are $C^1$ across the critical set. We extend the
weighted terms involving $X$ or $Y$ by zero there. Using
\begin{equation*}
 \langle\nabla v,\nabla|\nabla v|\rangle=X|\nabla v|,
\end{equation*}
we integrate the left side by parts to obtain
\begin{equation}\label{green-parts}
\begin{aligned}
 \tfrac12\int\eta^2 e^{-2av}|\nabla v|^{2p-2}\Delta|\nabla v|^2
 &\quad=-\tfrac12\int
 \big\langle\nabla\bigl(\eta^2 e^{-2av}|\nabla v|^{2p-2}\bigr),
                 \nabla|\nabla v|^2\big\rangle\\
 &\quad=-2\int\eta e^{-2av}|\nabla v|^{2p-1}
                    \langle\nabla\eta,\nabla|\nabla v|\rangle\\
 &\qquad+2a\int\eta^2 e^{-2av}|\nabla v|^{2p}X\\
 &\qquad-2(p-1)\int\eta^2 e^{-2av}|\nabla v|^{2p-2}
                    \bigl(X^2+|Y|^2\bigr).
\end{aligned}
\end{equation}

On the other hand, applying \eqref{stab} to $\eta e^{-av}|\nabla v|^p$,
we obtain
\begin{equation*}
 \frac34\int_M q\eta^2 e^{-2av}|\nabla v|^{2p}
 \le \frac34\int_M\bigl|\nabla(\eta e^{-av}|\nabla v|^p)\bigr|^2 .
\end{equation*}
Since
\begin{equation}\label{green-gradient}
 \nabla(e^{-av}|\nabla v|^p)
 = e^{-av}|\nabla v|^{p-1}
   \bigl(p\nabla|\nabla v|-a|\nabla v|\nabla v\bigr),
\end{equation}
it becomes
\begin{equation}\label{green-stability}
\begin{aligned}
 &\frac34\int_M q\eta^2 e^{-2av}|\nabla v|^{2p}
 \le \tfrac34\int e^{-2av}|\nabla v|^{2p}|\nabla\eta|^2\\
 &\qquad +\tfrac32\int\eta e^{-2av}|\nabla v|^{2p-1}
    \big\langle\nabla\eta,p\nabla|\nabla v|-a|\nabla v|\nabla v\big\rangle\\
 &\qquad +\tfrac34\int\eta^2 e^{-2av}|\nabla v|^{2p-2}
    \bigl(p^2(X^2+|Y|^2)-2apX|\nabla v|^2+a^2|\nabla v|^4\bigr).
\end{aligned}
\end{equation}
We next adjust the mixed term $X|\nabla v|^2$. Since $\eta$ has
compact support and $\Delta v=-|\nabla v|^2$ on its support,
\begin{equation}\label{green-div}
\begin{aligned}
 &0=\int\operatorname{div}\bigl(\eta^2 e^{-2av}|\nabla v|^{2p}\nabla v\bigr)
  =2\int\eta e^{-2av}|\nabla v|^{2p}\langle\nabla\eta,\nabla v\rangle\\
  &\qquad+\int\eta^2 e^{-2av}|\nabla v|^{2p-2}
       \bigl(2pX|\nabla v|^2-(2a+1)|\nabla v|^4\bigr).
\end{aligned}
\end{equation}
Combining \eqref{green-parts} and \eqref{green-stability} with the
integrated form of \eqref{boch}, we add $d$ times \eqref{green-div},
where $d\in\mathbb R$ will be chosen below. Collecting the terms
involving $\nabla\eta$ on the right gives
\begin{equation}\label{green-combined}
\begin{aligned}
 &\int \eta^2 e^{-2av}|\nabla v|^{2p-2}Q_{p,a,d}\\
 &\quad\le \int \eta e^{-2av}|\nabla v|^{2p-1}
 \big\langle\nabla\eta,
  (\tfrac32p-2)\nabla|\nabla v|
  -(\tfrac32a+2d)|\nabla v|\nabla v\big\rangle\\
 &\qquad+\tfrac34\int e^{-2av}|\nabla v|^{2p}|\nabla\eta|^2 ,
\end{aligned}
\end{equation}
where
\begin{align*}
 Q_{p,a,d}={}&\bigl(2p-\tfrac23-\tfrac34p^2\bigr)X^2
            +\bigl(2p-\tfrac34p^2\bigr)|Y|^2\\
 &+\bigl(-\tfrac43-2a+\tfrac32ap+2pd\bigr)X|\nabla v|^2
   +\bigl(\tfrac13-(2a+1)d-\tfrac34a^2\bigr)|\nabla v|^4 .
\end{align*}
Choose $d=7/24$. Since $\frac13\cdot\frac1{24}>(\frac1{12})^2$,
the Cauchy--Schwarz inequality gives
\begin{align*}
 Q_{2,0,7/24}
 &=\tfrac13 X^2+|Y|^2-\tfrac16 X|\nabla v|^2+\tfrac1{24}|\nabla v|^4\\
 &\ge c\bigl(X^2+|Y|^2+|\nabla v|^4\bigr)
\end{align*}
for some $c>0$. By continuity of the coefficients, the same lower bound
holds for $Q_{p,a,d}$ when $p<2$ is sufficiently close to $2$ and
$a>0$ is sufficiently small, possibly with a smaller $c$.
Applying Young's inequality to the cutoff terms in \eqref{green-combined} gives
\begin{equation}\label{cacc}
 \int \eta^2 e^{-2av}|\nabla v|^{2p-2}
       \bigl(|\nabla|\nabla v||^2+|\nabla v|^4\bigr)
 \le C\int e^{-2av}|\nabla v|^{2p}|\nabla\eta|^2 .
\end{equation}

We also need the term involving $q$ to estimate the barrier.
By \eqref{stab}, \eqref{green-gradient}, and \eqref{cacc},
\begin{align*}
 \int q\eta^2 e^{-2av}|\nabla v|^{2p}
 &\le 2\int \eta^2\bigl|\nabla(e^{-av}|\nabla v|^p)\bigr|^2
       +2\int e^{-2av}|\nabla v|^{2p}|\nabla\eta|^2\\
 &\le C\int e^{-2av}|\nabla v|^{2p}|\nabla\eta|^2 .
\end{align*}
Adding this estimate to \eqref{cacc}, we obtain
\begin{equation}\label{green-cacc-q}
 \int \eta^2 e^{-2av}|\nabla v|^{2p-2}
       \bigl(\bigl|\nabla|\nabla v|\bigr|^2+|\nabla v|^4+q|\nabla v|^2\bigr)
 \le C\int e^{-2av}|\nabla v|^{2p}|\nabla\eta|^2 .
\end{equation}
By approximation, we may take $\eta=\chi^p$ in \eqref{green-cacc-q},
where $0\le\chi\le1$ is a Lipschitz cutoff compactly supported in
$M\setminus\operatorname{supp}\rho$. Since $|\nabla\eta|^2=p^2\chi^{2p-2}|\nabla\chi|^2$ and
\begin{equation*}
 \chi^{2p-2}|\nabla v|^{2p}|\nabla\chi|^2
 =\bigl(\chi^{2p}|\nabla v|^{2p+2}\bigr)^{(p-1)/p}
  \bigl(|\nabla v|^2|\nabla\chi|^{2p}\bigr)^{1/p},
\end{equation*}
Young's inequality with conjugate exponents $p/(p-1)$ and $p$ gives
\begin{equation*}
 Cp^2\chi^{2p-2}|\nabla v|^{2p}|\nabla\chi|^2
 \le \tfrac12\chi^{2p}|\nabla v|^{2p+2}
     +C'|\nabla v|^2|\nabla\chi|^{2p}.
\end{equation*}
Multiplying by $e^{-2av}$ and integrating, we absorb the first term
on the right into the left side of \eqref{green-cacc-q} to obtain
\begin{equation}\label{green-absorption}
 \begin{aligned}
 &\int \chi^{2p}e^{-2av}|\nabla v|^{2p-2}
       \bigl(\bigl|\nabla|\nabla v|\bigr|^2+\tfrac12|\nabla v|^4
                     +q|\nabla v|^2\bigr)\\
 &\qquad\le C'\int e^{-2av}|\nabla v|^2|\nabla\chi|^{2p}.
 \end{aligned}
\end{equation}
Choose $\chi$ to be the product of a fixed cutoff vanishing near
$\operatorname{supp}\rho$ and equal to one outside a compact set $K$,
and a cutoff equal to one on $B^g_R\supset K$, zero outside $B^g_{2R}$,
with gradient bounded by $2/R$. The inner cutoff contributes a
uniformly bounded term since $\min_K G>0$. For fixed $\eps$, the
contribution of the outer cutoff to the right side of
\eqref{green-absorption} is at most
\begin{equation*}
 C R^{-2p}\eps^{-2-2a}\int_M|\nabla G|^2\ \longrightarrow\ 0
 \qquad\text{as }R\to\infty .
\end{equation*}
On $K$, the weight $e^{-2av}$ and the first two derivatives of $v$
are uniformly bounded for $0<\eps\le1$. Letting $R\to\infty$ first
and using $\bigl|\nabla|\nabla v|\bigr|\le|\nabla^2v|$ on $K$, we get
\begin{equation*}
 \int_M e^{-2av}
 \bigl(|\nabla v|^{2p-2}|\nabla|\nabla v||^2
       +|\nabla v|^{2p+2}+q|\nabla v|^{2p}\bigr)\le C
\end{equation*}
uniformly in $\eps$. The conclusion follows from Fatou's lemma as
$\eps\downarrow0$, since $v\to\log G$ smoothly on compact sets and
the weighted integrands vanish on $\{\nabla G=0\}$.
\end{proof}

\section{A complete conformal metric}\label{sec:conf}

Fix $3/2<p<2$ and $a>0$ as in Lemma~\ref{green}.
Since $2p-\tfrac34p^2>1$, we can choose $\gamma<1$ sufficiently
close to $1$ that $\gamma(2p-\tfrac34p^2)>1$. Equivalently,
\begin{equation*}
 \frac{3}{4\gamma}<\frac{2\gamma p-1}{\gamma^2p^2}.
\end{equation*}
Fix $\delta$ strictly between these bounds. Then \eqref{params} holds.
The upper bound is at most $1$, so $\delta<1$ and hence
$\gamma>3/4$. In particular, $\gamma p>1$.

\begin{proposition}\label{conf}
There exists a positive smooth $u$ with $-\Delta u\ge\delta qu$ such that
$h=e^{2f}g$, $f=\gamma\log u$, is complete. For each $o\in M$ there exists $c_o>0$ such that
\begin{equation}\label{floor}
 e^{f(x)}\ge c_o(1+d_h(o,x))^{-1/a}.
\end{equation}
\end{proposition}
\begin{proof}
Let $G$ and $w$ be as in Section~\ref{sec:green}.

\emph{Construction of a lower barrier.}
Set
\begin{equation}\label{barrier}
 H=\bigl(G^{2/p}+G^{-2a/p}w^2\bigr)^{1/(2\gamma)} .
\end{equation}
Since $G>0$ and $w^2=|\nabla\log G|^2$ is smooth, $H$ is smooth and
positive, even at the critical points of $G$. The two terms in
\eqref{barrier} give the bounds
\begin{equation*}
 H^\gamma\ge G^{1/p},\qquad H^\gamma\ge G^{-a/p}w
\end{equation*}
that we will use to prove completeness.

We first show that
\begin{equation}\label{barrier-integrals}
 \int_M\bigl(|\nabla H^{\gamma p}|^2+q H^{2\gamma p}\bigr)<\infty .
\end{equation}
Write $x_1=G^{1/p}$ and $x_2=G^{-a/p}w$, so that
$H^{2\gamma}=x_1^2+x_2^2$. Since $1<p<2$, we have
$H^{\gamma p}\le x_1^p+x_2^p=G+G^{-a}w^p$. Differentiating gives
\begin{equation*}
 \nabla H^{\gamma p}
 =\left(\frac{x_1}{H^\gamma}\right)^{2-p}\nabla G
  +\left(\frac{x_2}{H^\gamma}\right)^{2-p}\nabla(G^{-a}w^p).
\end{equation*}
Both coefficients are at most one. Thus, almost everywhere,
\begin{equation*}
 |\nabla H^{\gamma p}|\le|\nabla G|+
 pG^{-a}w^{p-1}|\nabla w|+aG^{-a}w^{p+1}.
\end{equation*}
The right side is square integrable by Lemma~\ref{green} and the
finite Dirichlet energy of $G$. For the other term in
\eqref{barrier-integrals}, we have
\begin{equation*}
 qH^{2\gamma p}\le 2qG^2+2qG^{-2a}w^{2p}.
\end{equation*}
Both terms are integrable by Section~\ref{sec:green}.
\vspace{0.5cm}

\emph{Solution above the barrier.}
Set
\begin{equation*}
 L=-\Delta-\delta q,\qquad F=\sqrt{1+(LH)^2}.
\end{equation*}
Choose a smooth nonincreasing function $\eta\colon\R\to[0,1]$ with
$\eta(t)=1$ for $t\le1$ and $\eta(t)=0$ for $t\ge2$.
Let $\{\Omega_j\}$ be a smooth exhaustion of $M$ by relatively compact
domains. On each $\Omega_j$ we solve
\begin{equation}\label{conf-dirichlet}
 Lu_j=F\eta(u_j/H)\quad\text{in }\Omega_j,\qquad
 u_j=H\quad\text{on }\partial\Omega_j.
\end{equation}
By stability \eqref{stab},
\begin{equation*}
 \lambda_1(L,\Omega_j)\ge(1-\delta)\lambda_1(-\Delta,\Omega_j)>0.
\end{equation*}
Thus we can solve $Lv_j=F$ in $\Omega_j$ with $v_j=H$ on the boundary.
Since $LH\le F\eta(1)=F$, $H$ is a subsolution of \eqref{conf-dirichlet}.
Since $Lv_j=F\ge F\eta(v_j/H)$, $v_j$ is a supersolution.
The maximum principle applied to $L(v_j-H)=F-LH\ge0$ gives $H\le v_j$.

Fix $j$. Since $H$ is
positive on $\overline{\Omega}_j$, we can choose
\begin{equation*}
 b_j>\|\eta'\|_\infty\max_{\overline{\Omega}_j}\frac{F}{H}.
\end{equation*}
Then for every $x\in\overline{\Omega}_j$ and $t\in\R$,
\begin{equation*}
 \frac{\partial}{\partial t}
 \left(F(x)\eta\left(\frac{t}{H(x)}\right)+b_jt\right)
 =\frac{F(x)}{H(x)}\eta'\left(\frac{t}{H(x)}\right)+b_j\ge0.
\end{equation*}
Starting with $v^{(0)}=H$, we solve the linear Dirichlet problems
\begin{equation*}
 (L+b_j)v^{(k+1)}=F\eta(v^{(k)}/H)+b_jv^{(k)},\qquad
 v^{(k+1)}|_{\partial\Omega_j}=H.
\end{equation*}
Since $\lambda_1(L+b_j,\Omega_j)>0$, the maximum principle applies
at each step. All the functions being compared agree on the boundary.
First,
\begin{equation*}
 (L+b_j)(v^{(1)}-H)=F\eta(1)-LH=F-LH\ge0,
\end{equation*}
so $v^{(1)}\ge v^{(0)}$. If $v^{(k)}\ge v^{(k-1)}$ for some $k\ge1$,
the monotonicity proved above gives
\begin{align*}
 (L+b_j)(v^{(k+1)}-v^{(k)})
 &=F\eta(v^{(k)}/H)+b_jv^{(k)}\\
 &\quad-F\eta(v^{(k-1)}/H)-b_jv^{(k-1)}\ge0.
\end{align*}
Thus $v^{(k+1)}\ge v^{(k)}$. For the upper bound, $v^{(0)}=H\le v_j$,
and whenever $v^{(k)}\le v_j$, we have
\begin{equation*}
 (L+b_j)(v_j-v^{(k+1)})
 =F\bigl(1-\eta(v^{(k)}/H)\bigr)+b_j(v_j-v^{(k)})\ge0.
\end{equation*}
The maximum principle therefore gives, by induction,
\begin{equation*}
 H=v^{(0)}\le v^{(1)}\le\cdots\le v^{(k)}\le v^{(k+1)}\le v_j.
\end{equation*}

Let $u_j$ be the pointwise limit of $v^{(k)}$ as $k\to\infty$.
On the fixed domain $\Omega_j$, the right sides of the linear problems
are bounded by $F+b_jv_j$, independently of $k$. The boundary data
are fixed, so global $W^{2,r}$ estimates with $r>4$ and Sobolev
embedding give uniform $C^{1,\alpha}$ bounds for some $\alpha>0$.
Schauder estimates then give uniform bounds for all derivatives up to
the boundary. By compactness and monotonicity, the sequence converges
smoothly to $u_j$. Passing to the limit gives
\begin{equation*}
 (L+b_j)u_j=F\eta(u_j/H)+b_ju_j,\qquad u_j|_{\partial\Omega_j}=H.
\end{equation*}
Canceling $b_ju_j$ gives \eqref{conf-dirichlet}, with $H\le u_j\le v_j$.
\vspace{0.5cm}

\emph{Uniform local bounds.}
Set
\begin{equation*}
 A_j=\{x\in\Omega_j:u_j(x)>2H(x)\},\qquad
 E_j=\int_{A_j}|\nabla u_j^{\gamma p}|^2 .
\end{equation*}
Since $u_j=H>0$ on $\partial\Omega_j$, we have $A_j\Subset\Omega_j$.
Extend $Z_j=(u_j^{\gamma p}-(2H)^{\gamma p})_+$ by zero outside
$\Omega_j$. This is a compactly supported Lipschitz function, and
\eqref{barrier-integrals} gives
\begin{equation*}
 \|\nabla Z_j\|_{L^2(M)}
 \le\sqrt{E_j}+\|\nabla(2H)^{\gamma p}\|_{L^2(M)}
 \le\sqrt{E_j}+C_H ,
\end{equation*}
where $C_H$ is independent of $j$. By the triangle inequality,
\eqref{stab}, and \eqref{barrier-integrals},
\begin{align}
 \left(\int_{A_j}q u_j^{2\gamma p}\right)^{1/2}
 &\le\left(\int_M qZ_j^2\right)^{1/2}
       +\left(\int_M q(2H)^{2\gamma p}\right)^{1/2}\notag\\
 &\le\sqrt{E_j}+C_H .\label{power-stability}
\end{align}

We apply integration by parts on \eqref{conf-dirichlet} by multiplying
$\phi_j=(u_j^{2\gamma p-1}-(2H)^{2\gamma p-1})_+$.
The right side vanishes on $A_j$,
thus we have
\begin{align*}
 \delta\int_{A_j}q u_j\phi_j
 &=\int_{A_j}\langle\nabla u_j,\nabla\phi_j\rangle\\
 &=\frac{2\gamma p-1}{\gamma^2p^2}
 \left(E_j-\int_{A_j}\left(\frac{2H}{u_j}\right)^{\gamma p-1}
 \langle\nabla u_j^{\gamma p},\nabla(2H)^{\gamma p}\rangle\right).
\end{align*}
Since $2H/u_j<1$ on $A_j$ and $\gamma p>1$, the absolute value
of the cross term is at most
\begin{equation*}
 \sqrt{E_j}\,\|\nabla(2H)^{\gamma p}\|_{L^2(M)}\le C_H\sqrt{E_j}
\end{equation*}
by the Cauchy--Schwarz inequality and \eqref{barrier-integrals}.
Using $u_j\phi_j\le u_j^{2\gamma p}$ and \eqref{power-stability}, we get
\begin{align*}
 \frac{2\gamma p-1}{\gamma^2p^2}E_j
 &\le C_H\sqrt{E_j}+\delta\int_{A_j}q u_j^{2\gamma p}\\
 &\le C_H\sqrt{E_j}+\delta(\sqrt{E_j}+C_H)^2 .
\end{align*}
It follows that
\begin{equation*}
 \left(\frac{2\gamma p-1}{\gamma^2p^2}-\delta\right)E_j
 \le C_H(1+\sqrt{E_j}).
\end{equation*}
The coefficient on the left is positive by \eqref{params}, so
$\sup_j E_j<\infty$.

The local $L^2$ estimate in Section~\ref{sec:green} now gives a
uniform local $L^2$ bound for $Z_j$. Since
$u_j^{\gamma p}\le Z_j+(2H)^{\gamma p}$ on $\Omega_j$, the functions
$u_j$ are locally bounded in $L^{2\gamma p}$ uniformly in $j$.
Also, $0\le Lu_j\le F$. Interior $W^{2,2\gamma p}$ estimates give
local H\"older bounds since $2\gamma p>2$ and $\dim M=4$.
As $H$ is smooth and positive, Schauder estimates applied to
\eqref{conf-dirichlet} give bounds for all derivatives on compact sets.
A subsequence therefore converges smoothly on compact sets to a
function $u\ge H$ satisfying
\begin{equation*}
 Lu=F\eta(u/H)\ge0.
\end{equation*}
\vspace{0.5cm}

\emph{Completeness of the metric.}
Since $u\ge H$, \eqref{barrier} gives
\begin{equation*}
 e^f=u^\gamma\ge G^{1/p},\qquad
 e^f\ge G^{-a/p}w,\qquad
 |\nabla_g(G^{-a/p})|\le (a/p)e^f .
\end{equation*}
Integration along curves from $o$ to $x$ gives
\begin{equation*}
 G^{-a/p}(x)\le G^{-a/p}(o)+(a/p)d_h(o,x).
\end{equation*}
Combining this with $e^f\ge G^{1/p}$ proves \eqref{floor}.

Let $\xi$ be any divergent piecewise smooth curve starting at $o$.
Since $g$ is complete, $\xi$ has infinite $g$-length, so we may
parametrize it by $g$-arclength $s\in[0,\infty)$. Write
$\ell(s)=L_h(\xi|_{[0,s]})$. For $0\le t\le s$ we have
$d_h(o,\xi(t))\le\ell(t)\le\ell(s)$. Thus \eqref{floor} gives
\begin{equation*}
 \ell(s)=\int_0^s e^{f(\xi(t))}\,\dd t
 \ge c_o\int_0^s(1+\ell(s))^{-1/a}\,\dd t
 =c_o s(1+\ell(s))^{-1/a}.
\end{equation*}
Hence $\ell(s)(1+\ell(s))^{1/a}\ge c_o s$, so $\ell(s)\to\infty$
as $s\to\infty$. Every divergent curve therefore has infinite
$h$-length, and $h$ is complete.
\end{proof}

\begin{remark}\label{incomplete}
A positive solution of the Jacobi equation need not give a complete
metric under the stability assumption alone. On Euclidean $\R^4$,
take $v=(1+|x|^2)^{-1}$ and $q_0=8(1+|x|^2)^{-2}$. Then $-\Delta v=q_0v$, so for compactly supported $\phi$ we have
\begin{equation*}
 \int_{\R^4} \bigl(|\nabla\phi|^2-q_0\phi^2\bigr)
       =\int_{\R^4}v^2|\nabla(\phi/v)|^2\ge0 .
\end{equation*}
Yet the length of a radial half-line in $v^{2\gamma}g_{\rm Eucl}$ is
$\int_0^\infty(1+r^2)^{-\gamma}\dd r<\infty$ since $\gamma>3/4$.
This example does not satisfy the uniform eigenvalue bound of
Lemma~\ref{rank}.
\end{remark}

\section{Weighted length and the radial Jacobian}\label{sec:radial}

Let $u$ and $f=\gamma\log u$ be as in Proposition~\ref{conf}.
Since $h=e^{2f}g$, the $h$-length of a curve $\xi$ is
\begin{equation*}
 \mathcal L(\xi)=\int_\xi u^\gamma\dd s_g=\int_\xi e^f\dd s_g .
\end{equation*}

\subsection{The second variation and an interior estimate}
Let $\xi:[0,L]\to M$ minimize $\mathcal L$ between its endpoints.
We use $g$-arclength $r$, write $T=\xi'$, and denote derivatives along
$\xi$ by primes. The first variation gives
\begin{equation*}
 \nabla_T T=\nabla f-f'T,\qquad
 f''=\nabla^2 f(T,T)+|\nabla f|^2-f'^2 .
\end{equation*}
Choose a $g$-orthonormal frame $E_1,E_2,E_3$ normal to $T$ with
$(\nabla_T E_i)^\perp=0$. For a piecewise $C^1$ function $\phi$, set
$V_i=\phi E_i$ and $\xi_{i,t}(r)=\exp^g_{\xi(r)}(tV_i(r))$.
Write $\delta^2_{V_i}\mathcal L$ for the second derivative of
$\mathcal L(\xi_{i,t})$ at $t=0$. Since the endpoints move along
$g$-geodesics, their acceleration terms vanish. Summing the second
variations as in \cite[proof of Lemma~2.6]{HWJFA} (where the formula
is written in terms of $u$) and using the formula for $f''$, we obtain
\begin{equation}\label{weighted-second}
 \sum_{i=1}^3\delta^2_{V_i}\mathcal L
 =\int_0^L e^f\bigl\{3\phi'^2+
 (\Delta f-f''-\Ric_g(T,T))\phi^2\bigr\}\dd r .
\end{equation}
Take $\phi=e^{-f/2}\eta$. Then $3e^f\phi'^2=3(\eta'-f'\eta/2)^2$ and
\begin{equation*}
 -\int_0^L f''\eta^2\dd r=-[f'\eta^2]_0^L+2\int_0^L f'\eta\eta'\dd r .
\end{equation*}
Using $-\Delta f\ge\gamma\delta q+\gamma^{-1}|\nabla f|^2$ in
\eqref{weighted-second} and setting $c_0=\gamma^{-1}-3/4>1/4$, we get
\begin{equation}\label{index}
 \sum_{i=1}^3\delta^2_{V_i}\mathcal L
 \le -[f'\eta^2]_0^L+
 \int_0^L\bigl(3\eta'^2-\eta\eta'f'-(P(T,T)+c_0 f'^2)\eta^2\bigr)\dd r .
\end{equation}
If $\eta(0)=\eta(L)=0$, the endpoints are fixed, so the left side is
nonnegative. Using $|\eta\eta'f'|\le c_0\eta^2 f'^2/2+\eta'^2/(2c_0)$
and $P(T,T)\ge0$, we obtain
\begin{equation}\label{intindex}
 \int_0^L\eta^2(P(T,T)+f'^2)\dd r\le C\int_0^L\eta'^2\dd r .
\end{equation}
For $0<\varepsilon<1/2$, let $I=[\varepsilon L,(1-\varepsilon)L]$.
Then
\begin{equation}\label{osc}
 \osc_I f:=\sup_I f-\inf_I f\le C_\varepsilon .
\end{equation}
Indeed, take $\eta=1$ on $I$ and extend it linearly to zero at $0$
and $L$. On each of the two end intervals, $|\eta'|=1/(\varepsilon L)$.
Since $P(T,T)\ge0$, \eqref{intindex} gives
\begin{equation*}
 \int_I f'^2\dd r
 \le C\int_0^L\eta'^2\dd r
 =C\,\frac{2\varepsilon L}{(\varepsilon L)^2}
 =\frac{2C}{\varepsilon L}.
\end{equation*}
For any $s,t\in I$, the Cauchy--Schwarz inequality now gives
\begin{equation*}
 |f(s)-f(t)|\le\int_I |f'|\dd r
 \le \sqrt L\left(\int_I f'^2\dd r\right)^{1/2}
 \le \sqrt{\frac{2C}{\varepsilon}} .
\end{equation*}
Taking the supremum over $s,t\in I$ proves \eqref{osc} with a bound
independent of $L$.

\subsection{Radial comparison}\label{sec:radial-comparison}
We use the mixed radial coordinates of \cite[Section~2]{MR}.
Fix $x\in M$. Along each radial $h$-geodesic from $x$, let $r$ and
$\ell$ denote the $g$- and $h$-arclengths, respectively. Write
$\dV=J_g(r,\theta)\dd r\dd\theta$, where $\dd\theta$ is the standard
measure on the $g$-unit sphere at $x$. We suppress $\theta$ below.
Since $dV_h=e^{4f}dV_g$ and $\dd\ell=e^f\dd r$ along each geodesic,
the usual $h$-polar Jacobian satisfies $J_g(r)=e^{-3f(r)}J_h(\ell(r))$.
Thus the weighted Jacobian in \cite[(2.1)]{MR} is $e^fJ_g$.
We estimate it by the second variation of $\mathcal L$, keeping the
term involving $f'^2$ for use in Section~\ref{sec:pairs}.

\begin{lemma}\label{jac}
Let $y$ lie before the cut point on the radial $h$-geodesic from $x$,
and let $L$ be the $g$-length from $x$ to $y$. Set
\begin{equation*}
 \langle f\rangle=\frac1L\int_0^L f(r)\dd r,\qquad
 E=\int_0^L r(1-r/L) f'(r)^2\dd r .
\end{equation*}
Then
\begin{equation}\label{radial}
 J_g(L)\le L^3\exp\bigl(2f(x)-f(y)-\langle f\rangle-c_0 E\bigr).
\end{equation}
\end{lemma}
\begin{proof}
Let $D=d_h(x,\cdot)$. Before the cut point, $\nabla_g D=e^f T$ and
$T=\partial_r$. Hence
\begin{equation*}
 (\log J_g)'=\operatorname{div}_g T
 =e^{-f}\sum_{i=1}^3\nabla_g^2 D(E_i,E_i).
\end{equation*}
Fix $0<s\le L$ and take $\eta(r)=r/s$ on $[0,s]$ in \eqref{index}.
The initial point stays fixed and the endpoint moves along a
$g$-geodesic with initial velocity $V_i(s)=e^{-f(s)/2}E_i(s)$.
The difference $\mathcal L(\xi_{i,t}|_{[0,s]})-D(\xi_{i,t}(s))$
has a minimum at $t=0$. Since the endpoint has zero $g$-acceleration,
\begin{align*}
 e^{-f(s)}\nabla_g^2 D(E_i(s),E_i(s))
 &=\nabla_g^2 D(V_i(s),V_i(s))\\
 &=\left.\frac{d^2}{dt^2}\right|_{t=0}D(\xi_{i,t}(s))
 \le \delta^2_{V_i}\mathcal L
\end{align*}
on $[0,s]$. Summing and using \eqref{index}, we obtain
\begin{equation*}
 (\log J_g)'(s)\le \frac3s-f'(s)
   -\frac1{s^2}\int_0^s\bigl(rf'(r)+r^2(P(T,T)+c_0 f'^2)\bigr)\dd r .
\end{equation*}
Since $P(T,T)\ge0$, we drop its contribution and subtract $3/s$
from both sides. The expansion at the pole gives $J_g(s)/s^3\to1$
as $s\to0$ (see \cite[proof of Lemma~2.2]{MR}).
Integrating from $0$ to $L$ and interchanging the order of integration, we obtain
\begin{align*}
 \log\frac{J_g(L)}{L^3}
 &\le f(x)-f(y)-\int_0^L\bigl(rf'(r)+c_0r^2f'(r)^2\bigr)
          \left(\int_r^L\frac{\dd s}{s^2}\right)\dd r\\
 &= f(x)-f(y)-\int_0^L(1-r/L)f'(r)\dd r-c_0 E,
\end{align*}
where we used $\int_r^L s^{-2}\dd s=1/r-1/L$. Integration by parts gives
\begin{equation*}
 -\int_0^L(1-r/L)f'(r)\dd r
 =-\bigl[(1-r/L)f(r)\bigr]_0^L-\frac1L\int_0^L f(r)\dd r
 =f(x)-\langle f\rangle .
\end{equation*}
Substituting this identity and exponentiating gives \eqref{radial}.
\end{proof}

\subsection{Polynomial growth of the weighted volume}
We first prove a polynomial bound to start the iteration in
Section~\ref{sec:pairs}.

\begin{theorem}\label{thm:poly}
Let $h=e^{2f}g$ be as in Proposition~\ref{conf} and let $d\mu=e^{2f}\dV$.
For every $o\in M$ there is a constant $C_o>0$ such that for all $R>0$,
\begin{equation}\label{poly}
 \mu(B_R^h(o))\le C_o R^4(1+R)^{4/a}\le C_o(1+R)^{4+4/a}.
\end{equation}
\end{theorem}
\begin{proof}
Fix $o$ and $R$. Let $y\in B_R^h(o)$ lie before the cut point on a
radial $h$-geodesic from $o$. Write $\ell=d_h(o,y)$ and let $L$ be
the $g$-length of this segment. Since the whole segment lies in
$B_R^h(o)$, \eqref{floor} gives $e^{-f}\le c_o^{-1}(1+R)^{1/a}$
along it. Thus
\begin{equation*}
 L=\int_0^\ell e^{-f}\dd t\le c_o^{-1}\ell(1+R)^{1/a},
 \qquad
 e^{-\langle f\rangle}\le c_o^{-1}(1+R)^{1/a},
\end{equation*}
where $t$ is $h$-arclength.

Since $\dd r=e^{-f}\dd\ell$, the weighted volume element in
$(\ell,\theta)$ coordinates is
\begin{equation*}
 d\mu=e^{2f(y)}J_g(L,\theta)\dd r\dd\theta
     =e^{f(y)}J_g(L,\theta)\dd\ell\dd\theta .
\end{equation*}
The factor $e^{f(y)}$ cancels the endpoint factor in \eqref{radial}.
Applying Lemma~\ref{jac} with $x=o$ and using $E\ge0$, we obtain
\begin{align*}
 e^{f(y)}J_g(L,\theta)
 &\le e^{2f(o)}L^3e^{-\langle f\rangle-c_0E}\\
 &\le e^{2f(o)}c_o^{-4}\ell^3(1+R)^{4/a}.
\end{align*}
Let $\ell_{\rm cut}(\theta)$ be the $h$-cut time in direction $\theta$.
Since $h$ is complete and its cut locus at $o$ has zero $\mu$-measure,
integration in polar coordinates gives
\begin{align*}
 \mu(B_R^h(o))
 &\le e^{2f(o)}c_o^{-4}(1+R)^{4/a}
 \int_{S_o^gM}\int_0^{\min\{R,\ell_{\rm cut}(\theta)\}}
       \ell^3\dd\ell\dd\theta\\
 &\le \frac{|\mathbb S^3|}{4}\,e^{2f(o)}c_o^{-4}R^4(1+R)^{4/a}.
\end{align*}
This proves \eqref{poly}.
\end{proof}

\section{A weighted volume comparison}\label{sec:pairs}

\begin{proposition}\label{volume}
For $h$ as in Proposition~\ref{conf} and $d\mu=e^{2f}\dV$ we have
\begin{equation*}
             \mu(B_R^h(o))\le C\kappa^{-1}R^2
\end{equation*}
for all $o\in M$ and $R>0$, with a universal constant $C$.
\end{proposition}

The main step is a comparison between two consecutive scales.
Fix $o\in M$ and write $B_R=B_R^h(o)$ and $V_R=\mu(B_R)$. We claim that
\begin{equation}\label{rec}
                      V_R^2\le C\kappa^{-1}R^2 V_{2R}.
\end{equation}
We prove this by integrating over ordered pairs of points in $B_R$.
We first average over interior points on each minimizing segment, then
integrate in the two endpoint variables. The measure at the interior
point will again be $\mu$.

\subsection{Interior points on a minimizing segment}
For each $x\in B_R$, both $\{x\}$ and the $h$-cut locus of $x$ have
zero $\mu$-measure. Thus, by Fubini's theorem, for almost every ordered
pair $(x,y)\in B_R\times B_R$ there is a unique minimizing $h$-geodesic
from $x$ to $y$ with $y$ before the cut point. Let $L=L(x,y)>0$ be
the $g$-length of this geodesic.

We group the pairs according to the length $L$. The intervals
$[2^j,2^{j+1})$, $j\in\mathbb Z$, partition $(0,\infty)$, so there
is a unique integer $j$ such that
\begin{equation*}
                  2^j\le L<2^{j+1}.
\end{equation*}
We call $D=2^j$ the dyadic scale of the pair. For each such $D$, define
\begin{equation*}
 \Omega_D=\{(x,y)\in B_R\times B_R:D\le L(x,y)<2D\},\qquad
 A_D=\iint_{\Omega_D}d\mu(x)\,d\mu(y).
\end{equation*}
The sets $\Omega_{2^j}$ are disjoint and cover $B_R\times B_R$ up to
a null set. Thus
\begin{equation*}
 V_R^2=\iint_{B_R\times B_R}d\mu(x)\,d\mu(y)
 =\sum_{j\in\mathbb Z} A_{2^j}.
\end{equation*}
We estimate $A_D$ for a fixed $D$ and sum over all scales in
Section~\ref{sec:angular}.

Fix a pair with $D\le L<2D$. Applying \eqref{intindex} with a cutoff
equal to $1$ on the middle third $[L/3,2L/3]$ and linear down to zero
at both endpoints, we obtain
\begin{equation*}
  \int_{L/3}^{2L/3}(P(T,T)+f'^2)\dd r\le C/L .
\end{equation*}
With $C$ as in this estimate, define the set of good parameters by
\begin{equation*}
 \mathcal G_{x,y}
 =\left\{s\in[L/3,2L/3]:P(T(s),T(s))\le \frac{6C}{L^2}\right\}.
\end{equation*}
By Chebyshev's inequality,
\begin{equation*}
 \bigl|[L/3,2L/3]\setminus\mathcal G_{x,y}\bigr|
 \le \frac{L^2}{6C}\int_{L/3}^{2L/3}P(T,T)\dd r\le\frac L6 .
\end{equation*}
Thus $|\mathcal G_{x,y}|\ge L/3-L/6=L/6$.

For any $s\in[L/3,2L/3]$, put $z=\xi(s)$ and $t=L-s$, where $\xi$
is the minimizing segment from $x$ to $y$. Since
$d_h(x,z)+d_h(z,y)=d_h(x,y)\le 2R$, at least one endpoint is within
$h$-distance $R$ of $z$. As both endpoints lie in $B_R$, the triangle
inequality gives $z\in B_{2R}$. Moreover, \eqref{osc} with
$\varepsilon=1/3$ gives $f(r)\ge f(z)-C_{1/3}$ throughout the middle
third. Hence
\begin{equation*}
 2R\ge d_h(x,y)=\int_0^L e^{f(r)}\dd r
 \ge\int_{L/3}^{2L/3} e^{f(r)}\dd r
 \ge\frac L3 e^{f(z)-C_{1/3}} .
\end{equation*}
Since $D\le L$, it follows that
\begin{equation}\label{length}
                 D e^{f(z)}\le L e^{f(z)}\le C R .
\end{equation}

\filbreak
The following one-dimensional estimate allows us to replace the average
$\langle f\rangle$ in \eqref{radial} by the value of $f$ at $z$.

\begin{lemma}\label{middle-mean}
Let $L>0$ and $f\in C^1([0,L])$. With $\langle f\rangle$ and $E$
as in Lemma~\ref{jac}, we have
\begin{equation*}
 |f(s)-\langle f\rangle|\le \sqrt E
 \qquad\text{for all }s\in[L/3,2L/3].
\end{equation*}
\end{lemma}
\begin{proof}
Integration by parts on the two intervals gives
\begin{align*}
 \int_0^s\frac rL f'(r)\dd r
 &=\frac sL f(s)-\frac1L\int_0^s f(r)\dd r,\\
 -\int_s^L\left(1-\frac rL\right)f'(r)\dd r
 &=\left(1-\frac sL\right)f(s)-\frac1L\int_s^L f(r)\dd r .
\end{align*}
Adding these identities and taking absolute values, we obtain
\begin{equation*}
 |f(s)-\langle f\rangle|
 \le \int_0^s\frac rL |f'|\dd r
      +\int_s^L\left(1-\frac rL\right)|f'|\dd r .
\end{equation*}
Write $w(r)=r(1-r/L)$. Multiplying and dividing by $\sqrt w$ and
applying the Cauchy--Schwarz inequality on each interval gives
\begin{align*}
 \int_0^s\frac rL|f'|\dd r
 &=\int_0^s\frac{r/L}{\sqrt w}\,\sqrt w\,|f'|\dd r\\
 &\le\left(\int_0^s\frac{(r/L)^2}{w}\dd r\right)^{1/2}
      \left(\int_0^s w f'^2\dd r\right)^{1/2},\\
 \int_s^L\left(1-\frac rL\right)|f'|\dd r
 &\le\left(\int_s^L\frac{(1-r/L)^2}{w}\dd r\right)^{1/2}
      \left(\int_s^L w f'^2\dd r\right)^{1/2}.
\end{align*}
We combine the two products using the Cauchy--Schwarz inequality in $\mathbb R^2$,
\begin{equation*}
 (a_1b_1+a_2b_2)^2\le (a_1^2+a_2^2)(b_1^2+b_2^2).
\end{equation*}
Since $\int_0^s w f'^2\dd r+\int_s^L w f'^2\dd r=E$, this gives
\begin{equation*}
 |f(s)-\langle f\rangle|^2
 \le E\left(\int_0^s\frac{(r/L)^2}{w}\dd r
     +\int_s^L\frac{(1-r/L)^2}{w}\dd r\right).
\end{equation*}
Using $w(r)=r(1-r/L)$, we compute
\begin{align*}
 \int_0^s\frac{(r/L)^2}{w}\dd r
 &=\int_0^s\left(\frac1{L-r}-\frac1L\right)\dd r
 =\log\frac{L}{L-s}-\frac sL,\\
 \int_s^L\frac{(1-r/L)^2}{w}\dd r
 &=\int_s^L\left(\frac1r-\frac1L\right)\dd r
 =\log\frac Ls-1+\frac sL .
\end{align*}
Since $L/3\le s\le 2L/3$, we have $s(L-s)\ge 2L^2/9$. Thus
\begin{equation*}
 |f(s)-\langle f\rangle|^2
 \le \left(\log\frac{L^2}{s(L-s)}-1\right)E
 \le \bigl(\log(9/2)-1\bigr)E\le E .
 \qedhere
\end{equation*}
\end{proof}

We return to the minimizing segment $\xi$.
Fix $1/4<c<c_0$ and choose $0<\sigma<1/6$ so small that
$(1-\sigma)(c_0-\sigma)>c$. Set $\ell_0=\sigma D$ and define
\begin{equation*}
 I_x=\int_0^{\ell_0} r f'(r)^2\dd r,\qquad
 I_y=\int_0^{\ell_0} r f'(L-r)^2\dd r.
\end{equation*}
We have
\begin{align*}
 E &\ge \int_0^{\ell_0}r(1-r/L)f'(r)^2\dd r
       +\int_{L-\ell_0}^L r(1-r/L)f'(r)^2\dd r\\
   &=\int_0^{\ell_0}r(1-r/L)\bigl(f'(r)^2+f'(L-r)^2\bigr)\dd r\\
   &\ge (1-\sigma)(I_x+I_y).
\end{align*}
Here the weight $r(1-r/L)$ is unchanged under $r\mapsto L-r$, and
$1-r/L\ge 1-\ell_0/L\ge 1-\sigma$ on $[0,\ell_0]$.
Combining this estimate with Lemma~\ref{middle-mean} at $z=\xi(s)$
and Young's inequality gives
\begin{align*}
 -\langle f\rangle-c_0E
 &\le -f(z)+\sqrt E-c_0E\\
 &\le -f(z)-(c_0-\sigma)E+\frac1{4\sigma}\\
 &\le -f(z)-c(I_x+I_y)+\frac1{4\sigma}.
\end{align*}
Substituting this bound into \eqref{radial} gives
\begin{equation}\label{penalty}
 J_g(L)\le C L^3\exp\bigl(2f(x)-f(y)-f(z)-c(I_x+I_y)\bigr).
\end{equation}

\subsection{A change of variables on the unit tangent bundle}
We want to integrate over the point $z$ and the direction $\theta=T(s)$
at $z$ so that we can use the bound on $P_z(\theta,\theta)$.
We first compute how the volume element changes when we move from
$(x,T(0))$ to $(z,T(s))$ along the segment.

\medskip

Write $S_gM=\{(x,\theta):|\theta|_g=1\}$ and let $d\theta$ denote the
round measure on $S_x^gM$. Since $h=e^{2f}g$, the map
\begin{equation*}
 S_x^gM\longrightarrow S_x^hM,\qquad \theta\longmapsto e^{-f(x)}\theta
\end{equation*}
is an isometry of the two unit spheres with their respective metrics.
Thus it preserves the angular measure. Under this identification,
Liouville's theorem says that the $h$-geodesic flow, parametrized by
$h$-arclength $\ell$, preserves
\begin{equation*}
 d\lambda_h=dV_h\,d\theta=e^{4f}dV_g\,d\theta .
\end{equation*}

We follow the same geodesics using $g$-arclength $s$. If $\xi$ starts
at $x$ with $g$-unit tangent $\theta_x$, the resulting flow on $S_gM$ is
\begin{equation*}
 \Phi_s(x,\theta_x)=(\xi(s),T(s)),\qquad T(s)=\frac{d\xi}{ds}.
\end{equation*}
For $|s|\le S$ the base point stays in $\overline B_S^g(x)$ because
$|T|_g=1$. This ball is compact by completeness of $g$, and the set
of unit vectors based there is also compact. Thus no trajectory can
escape in finite time, so the flow exists for all $s\in\mathbb R$.

We claim that $\Phi_s$ preserves
\begin{equation}\label{inv}
 d\lambda=e^{-f}d\lambda_h=e^{3f}dV_g\,d\theta .
\end{equation}
To see why the factor $e^{-f}$ appears, let $X_h$ and $X$ denote
differentiation along the flow with respect to $\ell$ and $s$,
respectively. Since $d\ell/ds=e^f$, the chain rule gives
$XF=e^f X_hF$ for any smooth function $F$ on $S_gM$. For compactly
supported $F$, invariance of $d\lambda_h$ gives
$\int_{S_gM}X_hF\dd\lambda_h=0$ by differentiation at time zero.
Consequently,
\begin{equation*}
 \int_{S_gM} XF\dd\lambda
 =\int_{S_gM} e^f(X_hF)e^{-f}\dd\lambda_h
 =\int_{S_gM} X_hF\dd\lambda_h=0 .
\end{equation*}
By the flow property $\Phi_{s+t}=\Phi_s\circ\Phi_t$, we have
$\partial_s(F\circ\Phi_s)=X(F\circ\Phi_s)$. Applying the preceding
identity to $F\circ\Phi_s$ gives
\begin{equation*}
 \frac{d}{ds}\int_{S_gM}F\circ\Phi_s\dd\lambda
 =\int_{S_gM}X(F\circ\Phi_s)\dd\lambda=0,
\end{equation*}
which proves the claim. In particular, for fixed $s$ and
$(z,\theta)=\Phi_s(x,\theta_x)$, invariance of \eqref{inv} gives
\begin{equation}\label{flow-jacobian}
 e^{3f(x)}dV_g(x)\,d\theta_x=e^{3f(z)}dV_g(z)\,d\theta .
\end{equation}

\begin{proposition}\label{prop:pair}
Fix a dyadic scale $D$. For each $(x,y)\in\Omega_D$, let
$\xi:[0,L]\to M$ be the minimizing $h$-geodesic from $x$ to $y$,
parametrized by $g$-arclength. Let $\mathcal A_D$ consist of all
quadruples $(z,\theta,s,t)$ obtained from these pairs by taking
\begin{equation*}
 s\in\mathcal G_{x,y},\qquad z=\xi(s),\qquad \theta=\xi'(s),\qquad t=L-s .
\end{equation*}
Then, with $c$, $I_x$ and $I_y$ as in \eqref{penalty}, we have
\begin{equation}\label{pair}
 A_D\le C D^2\int_{\mathcal A_D}
 e^{f(x)-cI_x}\,e^{f(y)-cI_y}\dd s\dd t\,d\theta\,d\mu(z).
\end{equation}
\end{proposition}
\begin{proof}
For each $x$, use the polar coordinates $(L,\theta_x)$ of $y$ from
Section~\ref{sec:radial-comparison}. Since $L$ is the $g$-length of the minimizing $h$-segment,
\begin{equation*}
 d\mu(x)\,d\mu(y)
 =e^{2f(x)+2f(y)}J_g(L,\theta_x)\,dV_g(x)\,d\theta_x\,dL .
\end{equation*}
For each $(x,y)\in\Omega_D$, we have $|\mathcal G_{x,y}|\ge L/6$, so
\begin{equation*}
 1\le \frac6L\int_{\mathcal G_{x,y}}\dd s .
\end{equation*}
Let $\mathcal B_D$ consist of the tuples $(x,\theta_x,L,s)$ for which
$(x,y)\in\Omega_D$ and $s\in\mathcal G_{x,y}$. Inserting the preceding
bound in the definition of $A_D$ and using polar coordinates, we obtain
\begin{align*}
 A_D
 &\le \iint_{\Omega_D}\left(\frac6L\int_{\mathcal G_{x,y}}\dd s\right)
       d\mu(x)\,d\mu(y)\\
 &=\int_{\mathcal B_D}\frac6L\,e^{2f(x)+2f(y)}
 J_g(L,\theta_x)\,dV_g(x)\,d\theta_x\,dL\,ds .
\end{align*}
With $z=\xi(s)$, the estimate \eqref{penalty} and $L<2D$ give
\begin{align*}
 \frac6L\,e^{2f(x)+2f(y)}J_g(L,\theta_x)
 &\le 6CL^2 e^{4f(x)+f(y)-f(z)-c(I_x+I_y)}\\
 &\le 24CD^2 e^{4f(x)+f(y)-f(z)-c(I_x+I_y)} .
\end{align*}

We now describe the same segment by its position and direction at
time $s$ and the two $g$-lengths from that point to the endpoints.
The change of variables is
\begin{equation*}
 (x,\theta_x,L,s)\longmapsto(z,\theta,s,t),
 \qquad (z,\theta)=\Phi_s(x,\theta_x),\quad t=L-s .
\end{equation*}
Starting at $(z,\theta)$, we recover $(x,\theta_x)$ by flowing
backward for time $s$ and reach $y$ by flowing forward for time $t$.
Thus the change of variables maps $\mathcal B_D$ bijectively onto
\begin{equation*}
 \mathcal A_D
 =\bigl\{(z,\theta,s,t):(\Phi_{-s}(z,\theta),s+t,s)\in\mathcal B_D\bigr\}.
\end{equation*}

By Tonelli's theorem we may integrate in $s$ last. For each fixed $s$,
the translation $t=L-s$ gives $dL=dt$, and \eqref{flow-jacobian}
gives the change of variables from $(x,\theta_x)$ to $(z,\theta)$.
Hence the full volume element transforms as
\begin{equation*}
 dV_g(x)\,d\theta_x\,dL\,ds
 =e^{3f(z)-3f(x)}dV_g(z)\,d\theta\,dt\,ds .
\end{equation*}
Substituting the bound for $J_g$ above and then changing variables, we get
\begin{align*}
 A_D
 &\le CD^2\int_{\mathcal B_D}
 e^{4f(x)+f(y)-f(z)-c(I_x+I_y)}\,dV_g(x)\,d\theta_x\,dL\,ds\\
 &= CD^2\int_{\mathcal A_D}
 e^{4f(x)+f(y)-f(z)-c(I_x+I_y)}
 e^{3f(z)-3f(x)}\,dV_g(z)\,d\theta\,dt\,ds\\
 &= CD^2\int_{\mathcal A_D}
 e^{f(x)+f(y)-c(I_x+I_y)}e^{2f(z)}\,dV_g(z)\,d\theta\,dt\,ds .
\end{align*}
Using $e^{2f(z)}dV_g(z)=d\mu(z)$ and integrating first in $s$ and $t$
by Tonelli's theorem, we obtain \eqref{pair}.
\end{proof}

To see how the two factors in \eqref{pair} depend on $s$ and $t$,
fix $D,z,\theta$ and parametrize the geodesic by $g$-arclength with
$\xi(0)=z$ and $T(0)=\theta$. Then $x=\xi(-s)$ and $y=\xi(t)$.
Writing $f(r)=f(\xi(r))$ in this parametrization, we have
\begin{equation*}
 I_x=\int_0^{\ell_0}r f'(-s+r)^2\dd r,\qquad
 I_y=\int_0^{\ell_0}r f'(t-r)^2\dd r .
\end{equation*}
Since $\ell_0=\sigma D$ is fixed, $e^{f(x)-cI_x}$ depends only on $s$
and $e^{f(y)-cI_y}$ only on $t$. In Lemma~\ref{ends} we use this
to bound each factor by a function of one variable and integrate
the two bounds separately.

\begin{remark}\label{rem:pair-domain}
We record the restrictions on the domain of integration in \eqref{pair}.
For $(z,\theta,s,t)\in\mathcal A_D$, we have $z\in B_{2R}$ and,
by \eqref{length}, $De^{f(z)}\le CR$. Since $s\in\mathcal G_{x,y}$,
$t=L-s$ and $D\le L<2D$, we also have
\begin{equation*}
 s,t\in[D/3,4D/3],\qquad
 P_z(\theta,\theta)\le 6C/L^2\le 6C/D^2 .
\end{equation*}
We use the bounds on $s$ and $t$ in Lemma~\ref{ends} and those on
$z$, $\theta$ and $D$ in Section~\ref{sec:angular}.
\end{remark}

\subsection{Integration up to the cut time}
The admissible values of $s$ and $t$ are coupled by the condition
that the entire segment minimize $h$-length. To integrate over this
set, we use two cut times based at $z$.

\begin{lemma}\label{ends}
For fixed $D,z,\theta$, let
$\mathcal A_D(z,\theta)=\{(s,t):(z,\theta,s,t)\in\mathcal A_D\}$,
where $\mathcal A_D$ is defined in Proposition~\ref{prop:pair}. Then
\begin{equation*}
 \int_{\mathcal A_D(z,\theta)}
       e^{f(x)-c I_x}e^{f(y)-c I_y}\dd s\dd t
       \le C D^2 e^{2f(z)} .
\end{equation*}
\end{lemma}
\begin{proof}
Let $\xi$ be the $h$-geodesic through $z$ with $\xi(0)=z$ and
$\xi'(0)=\theta$, parametrized by $g$-arclength. Thus $x=\xi(-s)$
and $y=\xi(t)$. We first estimate the factor at $x$.

\emph{Extending the segment past $x$.}
Measure $r$ from $x$ toward $y$ and write $f(r)=f(\xi(r-s))$,
so that $x,z,y$ correspond to $r=0,s,L$, respectively.
Recall that $\ell_0=\sigma D$ and $0<\sigma<1/6$.
The interval $[\ell_0,s]$ stays at least $\ell_0$ from both endpoints
of $[0,L]$, since $L-s=t\ge D/3$ by Remark~\ref{rem:pair-domain}.
As $\ell_0\ge\sigma L/2$, \eqref{osc} with $\varepsilon=\sigma/2$ gives
\begin{equation*}
 |f(\ell_0)-f(z)|\le C.
\end{equation*}
To apply \eqref{osc} near $x$, we extend the segment from $z$ past
$x$ so that $x$ becomes an interior point.

Let $S_-$ be the supremum of the $g$-lengths for which the backward
geodesic from $z$ minimizes $h$-length, allowing $S_-=\infty$.
Since the segment from $z$ to $x$ minimizes, $s\le S_-$.
We may discard the line $s=S_-$, which has measure zero. Set
\begin{equation*}
 d_-(s)=\min\left\{\ell_0,\frac{S_--s}{2}\right\}.
\end{equation*}
For brevity write $d=d_-(s)$. Since $s+d<S_-$, the extended
segment $[-d,s]$ minimizes $h$-length. Also,
$2d\le 2\sigma D<D/3\le s$, so $[-d,2d]$ is a minimizing subsegment.
Its middle third is exactly $[0,d]$. Thus \eqref{osc} with
$\varepsilon=1/3$ gives
\begin{equation*}
 |f(x)-f(d)|\le C.
\end{equation*}

\emph{The estimate at $x$.}
Only the variation of $f$ on $[d,\ell_0]$ remains to be controlled.
The two preceding estimates give
\begin{align*}
 f(x)-f(z)
 &= f(0)-f(d)+f(d)-f(\ell_0)+f(\ell_0)-f(s)\\
 &\le C+\int_d^{\ell_0}|f'(r)|\dd r .
\end{align*}
Since $I_x=\int_0^{\ell_0}r f'(r)^2\dd r$, completing the square gives
\begin{align*}
 f(x)-f(z)-cI_x
 &\le C+\int_d^{\ell_0}\bigl(|f'(r)|-cr f'(r)^2\bigr)\dd r\\
 &\le C+\int_d^{\ell_0}\frac{1}{4cr}\dd r
 = C+\frac{1}{4c}\log\frac{\ell_0}{d}.
\end{align*}
Since $c>1/4$, we have $\beta=1/(4c)<1$. Exponentiating gives
\begin{equation*}
 e^{f(x)-cI_x}\le C e^{f(z)}
 \left(\frac{\ell_0}{d_-(s)}\right)^\beta .
\end{equation*}

\emph{Integration in $s$ and $t$.}
Let $S_+$ be the forward cut time from $z$, measured in $g$-arclength,
and set $d_+(t)=\min\{\ell_0,(S_+-t)/2\}$. Reversing the geodesic
gives the same estimate at $y$ with $d_+(t)$ in place of $d_-(s)$.
By Remark~\ref{rem:pair-domain}, up to a set of measure zero,
\begin{equation*}
 \mathcal A_D(z,\theta)\subset J_-\times J_+,\qquad
 J_\pm=[D/3,4D/3]\cap(0,S_\pm).
\end{equation*}
For finite $S_-$, we have $d_-(s)=\ell_0$ when $S_--s\ge 2\ell_0$.
On the remaining interval we set $r=S_--s$, so $d_-(s)=r/2$.
Since $|J_-|\le D$ and $\beta<1$, we obtain
\begin{equation*}
 \int_{J_-}\left(\frac{\ell_0}{d_-(s)}\right)^\beta\dd s
 \le D+\int_0^{2\ell_0}\left(\frac{2\ell_0}{r}\right)^\beta\dd r
 = D+\frac{2\ell_0}{1-\beta}\le CD .
\end{equation*}
If $S_-=\infty$, the integrand is identically one. The same bound
holds on $J_+$. We can now integrate the product of the two upper
bounds over the enclosing rectangle to obtain
\begin{align*}
 &\int_{\mathcal A_D(z,\theta)}e^{f(x)-cI_x}e^{f(y)-cI_y}\dd s\dd t\\
 &\quad\le Ce^{2f(z)}
 \left(\int_{J_-}\left(\frac{\ell_0}{d_-(s)}\right)^\beta\dd s\right)
 \left(\int_{J_+}\left(\frac{\ell_0}{d_+(t)}\right)^\beta\dd t\right)
 \le CD^2e^{2f(z)} .
 \qedhere
\end{align*}
\end{proof}

\subsection{The angular estimate and iteration}\label{sec:angular}
\begin{proof}[Proof of Proposition~\ref{volume}]
Fix $z\in M$ and choose an orthonormal eigenbasis of $P_z$ with
eigenvalues $\lambda_1\ge\lambda_2\ge\lambda_3\ge\lambda_4$.
By Lemma~\ref{rank}, $\lambda_2\ge\lambda\kappa$ and $\lambda_4\ge0$.
Thus in this basis, for $\theta\in S_z^gM\cong S^3$,
\begin{equation*}
 P_z(\theta,\theta)=\sum_{i=1}^4\lambda_i\theta_i^2
 \ge \lambda\kappa(\theta_1^2+\theta_2^2).
\end{equation*}
Hence $P_z(\theta,\theta)\le 6C/D^2$ implies
$\theta_1^2+\theta_2^2\le 6C/(\lambda\kappa D^2)$.

For any $a\ge0$, we have
\begin{equation*}
 \int_{\{\theta\in S^3:\theta_1^2+\theta_2^2\le a\}}d\theta
 \le 2\pi^2a.
\end{equation*}
Taking $a=6C/(\lambda\kappa D^2)$ gives
\begin{equation}\label{angular}
  \int_{\{\theta:P_z(\theta,\theta)\le 6C/D^2\}}d\theta
        \le \frac{12\pi^2 C}{\lambda\kappa D^2}
        = \frac{C'}{\kappa D^2}.
\end{equation}
Using the restrictions on $z$ and $\theta$ in Remark~\ref{rem:pair-domain}
and integrating first in $s$ and $t$ in \eqref{pair}, we obtain
\begin{align*}
 A_D
 &\le CD^2\int_{B_{2R}}\chi_{\{De^{f(z)}\le CR\}}\\
 &\qquad{}\cdot\int_{\{\theta:P_z(\theta,\theta)\le 6C/D^2\}}
 \left(\int_{\mathcal A_D(z,\theta)}
 e^{f(x)-cI_x}e^{f(y)-cI_y}\dd s\dd t\right)d\theta\,d\mu(z).
\end{align*}
Applying Lemma~\ref{ends} to the inner integral and then using
\eqref{angular} to bound the integral over $\theta$, we get
\begin{align*}
 A_D
 &\le CD^4\int_{B_{2R}}\chi_{\{De^{f(z)}\le CR\}}e^{2f(z)}
 \left(\int_{\{\theta:P_z(\theta,\theta)\le 6C/D^2\}}d\theta\right)d\mu(z)\\
 &\le \frac C\kappa\int_{B_{2R}}\chi_{\{De^{f(z)}\le CR\}}
 D^2 e^{2f(z)}\dd\mu(z).
\end{align*}
For fixed $z$, let $j_0$ be the largest integer such that
$2^{j_0}e^{f(z)}\le CR$. Summing over the scales $D=2^j$ gives
\begin{equation*}
 \sum_{j\le j_0} 2^{2j}e^{2f(z)}
 =2^{2j_0}e^{2f(z)}\sum_{m=0}^\infty 4^{-m}
 \le \frac43 C^2R^2 .
\end{equation*}
Thus, summing the bounds for $A_{2^j}$ under the integral by Tonelli's
theorem gives $V_R^2\le C\kappa^{-1}R^2V_{2R}$, proving \eqref{rec}.

Set $F(R)=\kappa V_R/R^2$. By \eqref{rec}, there is a universal
constant $C>0$ such that $F(R)^2\le C^2 F(2R)$ for all $R>0$. Thus
\begin{equation*}
 \frac{F(2R)}{C^2}\ge \left(\frac{F(R)}{C^2}\right)^2.
\end{equation*}
Suppose that $F(R)>C^2$ for some $R>0$. Iterating this inequality
at the radii $R,2R,\ldots,2^{j-1}R$ gives
\begin{equation*}
 F(2^jR)\ge C^2\left(\frac{F(R)}{C^2}\right)^{2^j}.
\end{equation*}
Since $F(R)/C^2>1$, this lower bound grows exponentially in $2^j$.
On the other hand, \eqref{poly} gives
$F(r)\le C_o\kappa r^2(1+r)^{4/a}$ for all $r>0$.
Taking $r=2^jR$ with $R$ fixed gives a polynomial upper bound in $2^j$,
a contradiction as $j\to\infty$. Hence $F(R)\le C^2$ for all $R>0$,
which gives $V_R\le C^2\kappa^{-1}R^2$.
\end{proof}

\section{Proof of the rigidity theorem}\label{sec:proof}

\begin{proof}[Proof of Theorem~\ref{thm}]
By Lemma~\ref{rank} the induced metric and the Jacobi potential
satisfy the intrinsic inequalities of Section~\ref{sec:intrinsic}.
Choose $h$ as in Proposition~\ref{conf}. We apply
Proposition~\ref{volume} to construct cutoffs of small Dirichlet
energy for the original metric.
Fix $o\in M$ and write $r=d_h(o,x)$. For each integer $N\ge1$, define
\begin{equation*}
 \eta_N(x)=
 \begin{cases}
  1, & 0\le r\le 1,\\[4pt]
  1-\dfrac{\log r}{N\log 2}, & 1<r<2^N,\\[6pt]
  0, & r\ge 2^N.
 \end{cases}
\end{equation*}
Since $h$ is complete, each $\eta_N$ is a compactly supported
Lipschitz function. By \eqref{stab} and \eqref{energy},
\begin{equation*}
 \int_M q\eta_N^2\dV
 \le \int_M |\nabla_g\eta_N|^2\dV
 =\int_M|\nabla_h\eta_N|^2\dd\mu
 \le\frac{C}{N^2}\sum_{j=0}^{N-1}2^{-2j}V_{2^{j+1}}
 \le \frac{C}{\kappa N}.
\end{equation*}
Since $\eta_N\to1$ pointwise, we have $\int_M q\dV=0$.
Both summands in $q$ are nonnegative and continuous. They therefore
vanish identically.
\end{proof}

\begin{proof}[Proof of Corollary~\ref{growth}]
By Theorem~\ref{thm} we have $q\equiv0$, so $u=1$ satisfies the conclusions
of Proposition~\ref{conf}. Then $h=g$ and $d\mu=dV_g$. The claimed
volume estimate follows from Proposition~\ref{volume} with this choice.
For any $r_0>0$, replacing $r$ by $r/r_0$ in the preceding cutoff gives
a function equal to one on $B_{r_0}^g(o)$ with Dirichlet energy at most
$C/(\kappa N)$. Thus every compact set has zero capacity, which proves
parabolicity in the noncompact case.
\end{proof}

\begin{remark}\label{rem:volume-growth}
By Theorem~\ref{thm} and the Gauss equation, $\Ric_g\ge0$ and
$R_g=\overline R\ge\kappa$. Thus the volume bound in
Corollary~\ref{growth} also follows from Antonelli
\cite[Corollary~1.3]{Ant} and, when $M$ is noncompact, from Ge
\cite[Theorem~1.1]{Ge} or Kong and Zhu \cite[Theorem~1.4]{KZ}.
\end{remark}

\section{Volume growth and the eigenvalues of the Ricci tensor}
\label{sec:ricci-volume}

We give a direct proof of the following intrinsic volume estimate.
It illustrates how the two positive eigenvalues in Lemma~\ref{rank}
enter the argument of Section~\ref{sec:pairs}.

\begin{theorem}\label{thm:ricci-volume}
Let $(M^n,g)$ be a complete connected Riemannian manifold without
boundary, with $n\ge2$ and $\Ric_g\ge0$. Suppose that for some integer
$1\le k\le n$ and some $\kappa>0$, the $k$-th largest eigenvalue of
$\Ric_g$ is bounded below by $\kappa$ at every point. Then for every $o\in M$
and $R>0$,
\begin{equation*}
 \Vol_g(B_R^g(o))\le C(n,k)\,\kappa^{-k/2}R^{n-k}.
\end{equation*}
\end{theorem}

For $2\le k\le n$, the exponent $n-k$ is sharp. Indeed, on
$S^k(\sqrt{(k-1)/\kappa})\times\R^{n-k}$ the Ricci eigenvalues in
the sphere directions equal $\kappa$, and the volume of a ball of
large radius $R$ is comparable to $\kappa^{-k/2}R^{n-k}$.
For $k=1$, the scalar curvature is at least $\kappa$,
so the stronger bound $C(n)\kappa^{-1}R^{n-2}$ follows from
\cite[Corollary~1.3]{Ant}.

The proof uses the Liouville averaging argument of Kong and Zhu
\cite[Section~5]{KZ}. Here the second variation gives the required
integral bound directly for the Ricci tensor. For a related heat kernel
estimate under a lower bound on the sum of the smallest $n-k+1$ Ricci
eigenvalues, see Han \cite[Theorem~2.3]{Han} for $2\le k<n$.

\begin{proof}
Write $B_R=B_R^g(o)$ and $V_R=\Vol_g(B_R)$. In this proof $C$ depends
only on $n$ and $k$. If $k=n$, then $\Ric_g\ge\kappa g$. By the
Bonnet--Myers theorem, $\operatorname{diam} M\le\pi\sqrt{(n-1)/\kappa}$,
so Bishop volume comparison gives $\Vol_g(M)\le C\kappa^{-n/2}$.
Assume henceforth that $k<n$.

\emph{Counting pairs of points.}
For $0<L\le 2R$, let $E_L$ be the set of $(x,v)\in S_gM$ such that
the unit-speed geodesic $\xi_{x,v}$ with initial data $(x,v)$
minimizes on $[0,L]$ and both endpoints lie in $B_R$.
Let $d\lambda=dV_g(x)\,d\theta_x(v)$ be Liouville measure, where
$d\theta_x$ is the round measure on $S_x^gM$. For each $x\in B_R$,
use geodesic polar coordinates $(L,v)$ for the other endpoint.
The cut locus has measure zero, and the polar Jacobian is at most
$L^{n-1}$ by Bishop comparison. Since $d_g(x,y)\le 2R$ for
$x,y\in B_R$, integrating in $x$ gives
\begin{equation}\label{eq:ricci-pairs}
 \begin{aligned}
 V_R^2
 &\le\int_{B_R}\int_{S_x^gM}\int_0^{2R}
 \chi_{E_L}(x,v)L^{n-1}\dd L\,d\theta_x(v)\,dV_g(x)\\
 &=\int_0^{2R} L^{n-1}\lambda(E_L)\dd L .
 \end{aligned}
\end{equation}

\filbreak
\emph{Directions along minimizing segments.}
Fix $(x,v)\in E_L$ and write $\xi=\xi_{x,v}$. Let $\eta$ equal one on
$[L/3,2L/3]$ and decrease linearly to zero at the two endpoints.
Summing the second variation inequality over a parallel orthonormal
frame normal to $\xi$ and using $\Ric_g\ge0$, we obtain
\begin{equation*}
 \int_{L/3}^{2L/3}\Ric_g(\xi',\xi')\dd s
 \le \int_0^L\eta^2\Ric_g(\xi',\xi')\dd s
 \le (n-1)\int_0^L|\eta'|^2\dd s=\frac{6(n-1)}L .
\end{equation*}
Thus the set of $s$ in the middle third for which
$\Ric_g(\xi',\xi')>36(n-1)/L^2$ has length at most $L/6$.
Every point on $\xi$ lies in $B_{2R}$ since it is within $L/2\le R$
of one of the endpoints. Set
\begin{equation*}
 G_L=\left\{(z,\theta)\in S_gM:z\in B_{2R},\
 \Ric_g(\theta,\theta)\le\frac{36(n-1)}{L^2}\right\}.
\end{equation*}
Thus $\Phi_s(x,v)=(\xi(s),\xi'(s))$ belongs to $G_L$ for a set of
times of length at least $L/6$ in the middle third. Since the geodesic
flow preserves $d\lambda$, we obtain
\begin{align*}
 \frac L6\lambda(E_L)
 &\le\int_{E_L}\int_{L/3}^{2L/3}\chi_{G_L}(\Phi_s(x,v))\dd s\dd\lambda(x,v)\\
 &=\int_{L/3}^{2L/3}\lambda\bigl(\Phi_s(E_L)\cap G_L\bigr)\dd s
 \le \frac L3\lambda(G_L).
\end{align*}

\emph{The angular estimate.}
At each $z\in B_{2R}$ choose an orthonormal eigenbasis in which
the first $k$ eigenvalues are at least $\kappa$. If $(z,\theta)\in G_L$,
then
\begin{equation*}
 \kappa\sum_{i=1}^k\theta_i^2
 \le\Ric_g(\theta,\theta)\le\frac{36(n-1)}{L^2}.
\end{equation*}
For every $a>0$, the round measure on $S^{n-1}$ satisfies
\begin{equation*}
 \int_{\{\theta:\,\theta_1^2+\cdots+\theta_k^2\le a^2\}}d\theta
 \le C a^k .
\end{equation*}
Indeed, the projection onto the first $k$ coordinates has density
$|S^{n-k-1}|(1-|w|^2)^{(n-k-2)/2}$ on the unit ball in $\R^k$.
This density is bounded on $|w|\le1/2$, and for $a>1/2$ we use the
total measure of the sphere. Taking $a=6\sqrt{n-1}/(\sqrt\kappa L)$
and integrating over $z$ gives
\begin{equation*}
 \lambda(E_L)\le 2\lambda(G_L)
 \le C\kappa^{-k/2}L^{-k}V_{2R}.
\end{equation*}
Substitution into \eqref{eq:ricci-pairs} yields
\begin{equation*}
 V_R^2\le C\kappa^{-k/2}V_{2R}\int_0^{2R}L^{n-1-k}\dd L
 \le C\kappa^{-k/2}R^{n-k}V_{2R}.
\end{equation*}
By Bishop--Gromov comparison, $V_{2R}\le 2^n V_R$. Dividing by $V_R$
proves the theorem.
\end{proof}

\end{document}